\documentclass[11pt,reqno]{amsart}

\usepackage{amsmath,amssymb,amsthm}
\usepackage{mathtools}
\usepackage{booktabs}
\usepackage{xcolor}
\usepackage{cite}
\usepackage{tikz}
\usepackage{pgfplots}
\pgfplotsset{compat=1.18}
\usepackage[colorlinks=true,linkcolor=blue!50!black,citecolor=blue!50!black,urlcolor=blue!50!black]{hyperref}

\newtheorem{theorem}{Theorem}[section]
\newtheorem{proposition}[theorem]{Proposition}

\newtheorem{corollary}[theorem]{Corollary}
\theoremstyle{definition}

\newtheorem{remark}[theorem]{Remark}

\newcommand{\RR}{\mathbb{R}}

\newcommand{\CC}{\mathbb{C}}
\newcommand{\HH}{\mathcal{H}}

\makeatletter
\def\@setsubjclass{%
  \@footnotetext{{\bfseries\subjclassname.}\ \@subjclass\@addpunct.}}
\def\@setkeywords{%
  \@footnotetext{{\bfseries\keywordsname.}\ \@keywords\@addpunct.}}
\makeatother
\renewcommand{\subjclassname}{Mathematics Subject Classification (2020)}

\begin{document}

\title[Beyond Banach: PageRank and Hutchinson]{Beyond Banach: PageRank, Hutchinson, and the asymptotic Picard rate}

\author[D.J. Leko]{Domini J. Leko}
\address{
AI Research and Innovation Nexus for Africa (AIRINA Labs)\\
AI.Technipreneurs\\
Cotonou, B\'enin
\newline
African Center for Advanced Studies (ACAS)\\
Yaound\'e, Cameroon}
\email{domini.leko@airinalabs.africa}

\author[Y.U. Gaba]{Ya\'e U. Gaba}
\address{
AI Research and Innovation Nexus for Africa (AIRINA Labs)\\
AI.Technipreneurs\\
Cotonou, B\'enin
\newline
Sefako Makgatho Health Sciences University (SMU)\\
Pretoria, South Africa
\newline
African Center for Advanced Studies (ACAS)\\
Yaound\'e, Cameroon}
\email{gabayae@airinalabs.africa}



\begin{abstract}\noindent
PageRank and the Hutchinson operator of fractal image compression are both instances of the Banach contraction principle: on $(\Delta_{n-1}, \ell_1)$ with contraction constant the damping factor $\alpha$, and on the Hausdorff hyperspace of compact subsets of $\RR^d$ with contraction constant the largest Lipschitz factor $s$ of the IFS maps. The paper assembles two tools and reports an observation. The first tool is a Lipschitz-parametric packaging of the Rus--Petru\c{s}el--Petru\c{s}el data-dependence inequality into a modulus of continuity for the fixed-point map, used to derive joint $(\alpha, v)$-sensitivity for PageRank and to recover the collage theorem through the underlying data-dependence step. The second tool is an asymptotic-rate statement for affine contractions on finite-dimensional normed spaces, identifying the true Picard rate with the spectral radius of the linear part. The observation is an application-level dichotomy: the Banach bound $q^k$ is loose by an exponential factor $(|\lambda_2(S)|)^{-k}$ for PageRank in the $\ell_1$ norm, while it is tight (true rate $s$) for the Hutchinson operator on $\HH(\RR^d)$; the gap exists because PageRank admits a linearisation with a usable spectral gap while Hutchinson does not. Experiments on a preferential-attachment graph and on Barnsley's fern confirm both predictions quantitatively.
\end{abstract}

\maketitle

\section{Introduction}

The Banach contraction principle \cite{Banach1922} states that a self-map $T$ of a complete metric space $(X, d)$ satisfying $d(T x, T y) \le q\, d(x, y)$ for some $q \in [0, 1)$ has a unique fixed point $x^\ast$, approached by the Picard orbit $x_{n+1} = T x_n$ at the rate
\[
d(x_n, x^\ast) \le \frac{q^n}{1 - q}\, d(x_0, T x_0).
\]
In most textbooks this is a lemma for proving existence of solutions to ordinary differential equations, and the applied content stops there. In reality the principle is the mathematical engine behind two foundational algorithms that shaped the web era: the ranking of web pages by Google's PageRank algorithm \cite{PageBrin1999, LangvilleMeyer2006}, which structured web search for a decade and a half, and the compression of images by iterated function systems \cite{Hutchinson1981, Barnsley1988}, which pioneered fractal-based codecs in the late 1980s and early 1990s. The point of this note is to present both as explicit instances of the Banach iteration, with the quantitative rate and sensitivity constants in each case made visible.

The two systems live on different complete metric spaces. PageRank lives on the probability simplex $\Delta_{n-1} \subset \RR^n$ with the total-variation ($\ell_1$) distance: the state is a probability distribution over $n$ web pages, and the Google matrix $G_\alpha$ transports probability through the link graph. Fractal image compression lives on the hyperspace $\HH(\RR^2)$ of non-empty compact subsets of $\RR^2$ with the Hausdorff metric $d_H$: the state is a compact set approximating a target image, and the Hutchinson operator applies a finite collection of affine contractions and takes the union. In each case the self-map is a Banach contraction and the system computes its unique fixed point by Picard iteration.

The contraction constants are what one would guess: for PageRank it is the damping factor $\alpha$ (Google uses $\alpha = 0.85$); for an iterated function system $\left\lbrace w_1, \ldots, w_N \right\rbrace$ it is $s = \max_i \mathrm{Lip}(w_i)$. The convergence rates and sensitivity bounds all read off from the Banach iteration and its data-dependence corollary (sometimes called the \emph{collage theorem} in the image-compression literature \cite{BarnsleyEHL1986,Barnsley1988}).

Section~\ref{sec:banach} fixes notation and states Banach's theorem in the form we use, together with the Rus--Petru\c{s}el--Petru\c{s}el data-dependence inequality \cite{RusPetruselPetrusel2008} and the collage corollary. Section~\ref{sec:pagerank} does PageRank: Google matrix, contraction in $\ell_1$, convergence rate, and sensitivity to $\alpha$. Section~\ref{sec:ifs} does fractal image compression: Hutchinson operator, contraction in $d_H$, collage theorem, and the compression recipe. Section~\ref{sec:unified} assembles the two tools and formulates the application-level dichotomy: the Lipschitz-parametric sensitivity theorem (Theorem~\ref{thm:param-sens}), which is a textbook-adjacent sharpening of Rus--Petru\c{s}el--Petru\c{s}el \cite{Berinde2007,RusPetruselPetrusel2008} that we rely on for the specific families arising below, and an asymptotic-rate theorem (Theorem~\ref{thm:rate-linear}, Corollary~\ref{cor:pagerank-rate}, Proposition~\ref{prop:ifs-rate}) whose content for our purposes is the \emph{observation} that the Banach rate is sharp for Hutchinson but loose for PageRank in the $\ell_1$ norm, with true rate $\alpha|\lambda_2(S)|$ where $S$ is the dangling-fixed link matrix. Section~\ref{sec:numerical} validates both theorems numerically on a preferential-attachment graph and on Barnsley's fern. Section~\ref{sec:discussion} closes with three open problems.

\section{The Banach contraction principle}\label{sec:banach}

Three statements will carry the entire paper: the Banach iteration bound, the Rus--Petru\c{s}el--Petru\c{s}el data-dependence inequality, and the collage corollary. We state them in the exact form that Sections~\ref{sec:pagerank}--\ref{sec:unified} will cite, and no more. All three are standard; we include the proof of the data-dependence inequality and of the collage corollary because their structure is used again in Section~\ref{sec:unified}.

\begin{theorem}[Banach \cite{Banach1922}]\label{thm:banach}
Let $(X, d)$ be a complete metric space and $T\colon X \to X$ a map satisfying $d(T x, T y) \le q\, d(x, y)$ for all $x, y \in X$ and some $q \in [0, 1)$. Then $T$ has a unique fixed point $x^\ast \in X$, and for every $x_0 \in X$ the Picard orbit $x_{n+1} = T x_n$ converges to $x^\ast$ with
\begin{equation}\label{eq:banach-rate}
d(x_n, x^\ast) \le q^n\, d(x_0, x^\ast), \qquad d(x_n, x^\ast) \le \frac{q^n}{1 - q}\, d(x_0, x_1).
\end{equation}
\end{theorem}

Two more statements are useful. The first is data dependence: fixed points depend continuously on the map in the sup-sense.

\begin{theorem}[Rus--Petru\c{s}el--Petru\c{s}el \cite{RusPetruselPetrusel2008}]\label{thm:dd}
Let $T_1, T_2\colon X \to X$ be self-maps of a complete metric space, with $T_1$ a $q$-contraction and $T_2$ having at least one fixed point $y^\ast$. If $\sup_{x \in X} d(T_1 x, T_2 x) \le \eta$, then the fixed point $x^\ast$ of $T_1$ satisfies
\begin{equation}\label{eq:dd}
d(x^\ast, y^\ast) \le \frac{\eta}{1 - q}.
\end{equation}
\end{theorem}

\begin{proof}
From the triangle inequality, the contraction of $T_1$, and $T_2 y^\ast = y^\ast$,
\[
d(x^\ast, y^\ast) \le d(T_1 x^\ast, T_1 y^\ast) + d(T_1 y^\ast, T_2 y^\ast) \le q\, d(x^\ast, y^\ast) + \eta,
\]
so $(1 - q)\, d(x^\ast, y^\ast) \le \eta$.
\end{proof}

The second data-dependence statement is the specialisation used in the image-compression literature: if a contraction nearly fixes a candidate point, then its Banach fixed point is close to the candidate.

\begin{corollary}[Collage inequality]\label{cor:collage}
Let $T\colon X \to X$ be a $q$-contraction with fixed point $x^\ast$. For every $y \in X$,
\begin{equation}\label{eq:collage}
d(x^\ast, y) \le \frac{d(T y, y)}{1 - q}.
\end{equation}
\end{corollary}

\begin{proof}
By the triangle inequality and the contraction property of $T$,
\[
d(x^\ast, y) \le d(x^\ast, T y) + d(T y, y) = d(T x^\ast, T y) + d(T y, y) \le q\, d(x^\ast, y) + d(T y, y),
\]
so $(1 - q)\, d(x^\ast, y) \le d(T y, y)$, which rearranges to~\eqref{eq:collage}.
\end{proof}

\section{PageRank as a Banach fixed point}\label{sec:pagerank}

The PageRank vector is the stationary distribution of a column-stochastic matrix with a spectral gap manufactured by the damping term. The Perron--Frobenius theorem gives existence; we give a direct $\ell_1$-contraction proof instead, in a form that will later let Corollary~\ref{cor:pagerank-rate} read off the exact Picard rate from the second eigenvalue of the link matrix. The link matrix itself encodes a random-surfer model \cite{PageBrin1999}: at each step, with probability $\alpha \in (0, 1)$ follow a uniformly random outgoing link of the current page, with probability $1 - \alpha$ teleport uniformly to any page. The parameter $\alpha$ is the \emph{damping factor}, set to $0.85$ in Google's original description \cite{PageBrin1999}.

\subsection{The Google matrix}

Let $\mathrm{out}(j) \ge 0$ be the out-degree of page $j$. Define the link matrix $S \in \RR^{n \times n}$ by
\[
S_{ij} = \begin{cases}
\tfrac{1}{\mathrm{out}(j)}, & \text{if } (j, i) \in E \text{ and } \mathrm{out}(j) > 0, \\
\tfrac{1}{n}, & \text{if } \mathrm{out}(j) = 0, \\
0, & \text{otherwise.}
\end{cases}
\]
The convention on dangling pages ($\mathrm{out}(j) = 0$) is to redistribute the lost mass uniformly, so that every column of $S$ sums to $1$: $S$ is \emph{column-stochastic}. The Google matrix is
\begin{equation}\label{eq:google-matrix}
G_\alpha := \alpha S + (1 - \alpha)\, \tfrac{1}{n}\, e\, e^\top,
\end{equation}
where $e = (1, \ldots, 1)^\top \in \RR^n$. The matrix $G_\alpha$ is a convex combination of the two column-stochastic matrices $S$ and $\tfrac{1}{n} e e^\top$, so it is itself column-stochastic. Moreover every entry of $G_\alpha$ is at least $(1 - \alpha)/n > 0$, so $G_\alpha$ is strictly positive.

The PageRank vector $\pi \in \Delta_{n-1}$ is the unique probability vector satisfying $G_\alpha \pi = \pi$. Its existence and uniqueness is a Perron--Frobenius consequence of positivity and column-stochasticity. We give a Banach-contraction proof of the same fact and of the convergence rate.

\subsection{Contraction in $\ell_1$}

Equip $\RR^n$ with the $\ell_1$-norm $\|x\|_1 = \sum_i |x_i|$ and the subset $\Delta_{n-1} = \left\lbrace x \ge 0 : e^\top x = 1 \right\rbrace$ with the induced metric $d_1(x, y) = \|x - y\|_1$. Since $\Delta_{n-1}$ is a closed subset of $\RR^n$, $(\Delta_{n-1}, d_1)$ is a complete metric space.

Define $T\colon \Delta_{n-1} \to \Delta_{n-1}$ by $T x = G_\alpha x$. The map is well-defined because $G_\alpha$ is column-stochastic ($G_\alpha$ preserves the simplex).

\begin{theorem}\label{thm:pagerank}
The map $T\colon \Delta_{n-1} \to \Delta_{n-1}$ defined by $T x = G_\alpha x$ is an $\alpha$-contraction on $(\Delta_{n-1}, d_1)$. In particular $T$ has a unique fixed point $\pi \in \Delta_{n-1}$ and for any $x_0 \in \Delta_{n-1}$,
\begin{equation}\label{eq:pagerank-rate}
\|G_\alpha^k x_0 - \pi\|_1 \le \alpha^k\, \|x_0 - \pi\|_1.
\end{equation}
\end{theorem}

\begin{proof}
Take $x, y \in \Delta_{n-1}$. The difference $z := x - y$ satisfies $e^\top z = 0$ (mean-zero vector). Then
\[
T x - T y = G_\alpha z = \alpha S z + (1 - \alpha)\, \tfrac{1}{n}\, e\, e^\top z = \alpha S z,
\]
since $e^\top z = 0$ kills the second term. It remains to show $\|S z\|_1 \le \|z\|_1$ for any mean-zero $z$.

Write $z = z^+ - z^-$ with $z^+, z^- \ge 0$ and disjoint support; mean-zero means $e^\top z^+ = e^\top z^-$. Because $z^+$ and $z^-$ are nonnegative with disjoint support, $\|z\|_1 = \|z^+\|_1 + \|z^-\|_1 = e^\top z^+ + e^\top z^-$. Then
\[
\|S z\|_1 = \|S z^+ - S z^-\|_1 \le \|S z^+\|_1 + \|S z^-\|_1 = e^\top z^+ + e^\top z^- = \|z\|_1,
\]
using $\|S u\|_1 = e^\top (S u) = (e^\top S) u = e^\top u = \|u\|_1$ for $u \ge 0$ (since $S$ is column-stochastic, $e^\top S = e^\top$). Hence $\|T x - T y\|_1 = \|\alpha\, S z\|_1 = \alpha\, \|S z\|_1 \le \alpha\, \|z\|_1 = \alpha\, \|x - y\|_1$.

The remaining claims (existence, uniqueness, convergence rate) are Theorem~\ref{thm:banach} applied with $q = \alpha$.
\end{proof}

\begin{remark}
The bound in the proof is tight \emph{in the single-step worst-case sense}: there exist mean-zero $z$ with $\|S z\|_1 = \|z\|_1$ (for example $z = e_i - e_j$ when $S e_i$ and $S e_j$ have disjoint support). The step-wise contraction constant $\alpha$ in Theorem~\ref{thm:pagerank} cannot be improved without additional structural assumptions on the link graph. As Corollary~\ref{cor:pagerank-rate} will show, however, the \emph{asymptotic} Picard rate is strictly smaller than $\alpha$, governed by $|\lambda_2(S)|$; the looseness of the Banach bound is a looseness of the $\ell_1$ norm, not of the fixed-point reasoning.
\end{remark}

\subsection{Convergence rate}

Theorem~\ref{thm:pagerank} and~\eqref{eq:pagerank-rate} give an explicit iteration budget. To reach $\|x^{(k)} - \pi\|_1 \le \varepsilon$ with starting point $x^{(0)}$,
\[
k \;\ge\; \frac{\log(\|x^{(0)} - \pi\|_1 / \varepsilon)}{\log(1/\alpha)}.
\]
Taking $x^{(0)}$ to be the uniform distribution gives $\|x^{(0)} - \pi\|_1 \le 2$ (any two distributions are at $\ell_1$-distance at most $2$), so $\varepsilon = 10^{-6}$ and $\alpha = 0.85$ require $k \ge \log(2 \cdot 10^6) / \log(1/0.85) \approx 90$ matrix--vector products at the Banach $q^k$ bound. The original PageRank computation~\cite{PageBrin1999} reports convergence in $50$--$100$ iterations at a looser tolerance $\varepsilon \approx 10^{-4}$, for which the Banach budget drops to $k \ge \log(2 \cdot 10^4) / \log(1/0.85) \approx 61$; the $50$--$100$ range is consistent with Banach once one accounts for the faster asymptotic rate $\alpha|\lambda_2(S)|$ discussed in Corollary~\ref{cor:pagerank-rate} below. The survey~\cite{LangvilleMeyer2006} reaches similar conclusions.

\subsection{Sensitivity to $\alpha$}

Reporting a different damping factor changes the ranking. The sensitivity is a direct application of Theorem~\ref{thm:dd}; a complementary analytic viewpoint, parametrising $\pi_\alpha$ as a function of $\alpha$, is developed in Boldi--Santini--Vigna~\cite{BoldiSantiniVigna2005}.

\begin{proposition}\label{prop:pagerank-sens}
Let $\pi_\alpha$ and $\pi_\beta$ denote the PageRank vectors for damping factors $\alpha, \beta \in (0, 1)$ with $\alpha \le \beta$ on the same link matrix $S$. Then
\begin{equation}\label{eq:pagerank-sens}
\|\pi_\alpha - \pi_\beta\|_1 \le \frac{2 (\beta - \alpha)}{1 - \alpha}.
\end{equation}
\end{proposition}

\begin{proof}
Apply Theorem~\ref{thm:dd} with $T_1 x = G_\alpha x$ (a contraction with constant $\alpha$, fixed point $\pi_\alpha$) and $T_2 x = G_\beta x$ (a contraction with constant $\beta$, fixed point $\pi_\beta$). We have
\[
G_\alpha x - G_\beta x = (\alpha - \beta) S x + (\beta - \alpha)\, \tfrac{1}{n}\, e\, e^\top x = (\beta - \alpha)\!\left(\tfrac{1}{n} e\, e^\top x - S x\right).
\]
For $x \in \Delta_{n-1}$, $e^\top x = 1$, so $\tfrac{1}{n} e\, e^\top x = \tfrac{1}{n} e$ (the uniform vector). Both $\tfrac{1}{n} e$ and $S x$ lie in $\Delta_{n-1}$, so $\|\tfrac{1}{n} e - S x\|_1 \le 2$. Hence
\[
\eta := \sup_{x \in \Delta_{n-1}} \|G_\alpha x - G_\beta x\|_1 \le 2(\beta - \alpha).
\]
Theorem~\ref{thm:dd} applied with the contraction constant $\alpha$ of $T_1$ gives the stated bound. (The symmetric application with $\beta$ as contraction constant yields the weaker bound $2(\beta-\alpha)/(1-\beta)$, which is strictly larger because $\alpha \le \beta$.)
\end{proof}

PageRank has now been developed as a Banach contraction with constant $\alpha$ on the simplex $\Delta_{n-1}$ in $\ell_1$. The second system of the paper lives on a very different metric space --- the hyperspace of compact subsets of $\RR^d$ with the Hausdorff metric --- and controls the compression of self-similar images.

\section{Fractal image compression}\label{sec:ifs}

Self-similar images --- a fern leaf, a coastline, a cloud --- are efficiently encoded as the attractor of a small iterated function system \cite{Hutchinson1981,Barnsley1988}. The compression method rests on two mathematical facts: the Hutchinson operator is a Banach contraction on the Hausdorff hyperspace, and the quality of a candidate compressor is controlled by its collage error. Both are classical; our task here is to state them in the form that Theorem~\ref{thm:param-sens} below will subsume. We model an image as a non-empty compact subset $A \subset \RR^d$ (the set of ``on'' pixels at infinite resolution) and compress it by identifying it with the attractor of an iterated function system.

\subsection{The Hutchinson operator}

Let $(X, d)$ be a complete metric space (we have $X = \RR^2$ in mind). The hyperspace
\[
\HH(X) := \{A \subset X : A \text{ non-empty and compact}\}
\]
carries the Hausdorff metric
\[
d_H(A, B) := \max\!\left\{\sup_{a \in A} \inf_{b \in B} d(a, b),\ \sup_{b \in B} \inf_{a \in A} d(a, b)\right\}.
\]
A classical result \cite[Thm.~2.6.4]{Barnsley1988} (building on the Blaschke selection theorem and the Hausdorff metric construction) says $(\HH(X), d_H)$ is itself complete whenever $(X, d)$ is complete.

An \emph{iterated function system} (IFS) on $X$ is a finite collection $\left\lbrace w_1, \ldots, w_N \right\rbrace$ of contractions $w_i\colon X \to X$ with Lipschitz constants $s_i \in [0, 1)$. The \emph{Hutchinson operator} is
\begin{equation}\label{eq:hutchinson}
W\colon \HH(X) \to \HH(X), \qquad W(A) := \bigcup_{i=1}^N w_i(A).
\end{equation}
Each $w_i(A)$ is compact (continuous image of compact is compact), and a finite union of compacts is compact, so $W$ maps $\HH(X)$ to itself.

\begin{theorem}[Hutchinson \cite{Hutchinson1981}]\label{thm:hutchinson}
The Hutchinson operator $W$ is an $s$-contraction on $(\HH(X), d_H)$ with
\[
s := \max_{i = 1, \ldots, N} s_i < 1.
\]
In particular $W$ has a unique fixed set $A^\ast \in \HH(X)$, called the \emph{attractor} of the IFS, and for every $A_0 \in \HH(X)$ the Picard orbit $A_{k+1} = W(A_k)$ converges to $A^\ast$ with
\begin{equation}\label{eq:hutchinson-rate}
d_H(A_k, A^\ast) \le s^k\, d_H(A_0, A^\ast).
\end{equation}
\end{theorem}

\begin{proof}
We show $d_H(W(A), W(B)) \le s\, d_H(A, B)$ for $A, B \in \HH(X)$ in two steps.

\emph{Step 1 (each component contracts).} For every $i$ and every $a \in A$, there is $b \in B$ with $d(a, b) \le d_H(A, B)$, hence $d(w_i(a), w_i(b)) \le s_i\, d(a, b) \le s\, d_H(A, B)$. Taking $\sup_{a \in A} \inf_{b' \in B} d(w_i(a), w_i(b'))$ and the symmetric sup,
\[
d_H(w_i(A), w_i(B)) \le s\, d_H(A, B).
\]

\emph{Step 2 ($d_H$ and finite union.)} We claim that for any non-empty compacts $C_1, \ldots, C_N$ and $D_1, \ldots, D_N$,
\begin{equation}\label{eq:hausdorff-union}
d_H\!\left(\bigcup_i C_i,\ \bigcup_i D_i\right) \le \max_i d_H(C_i, D_i).
\end{equation}
Write $\delta := \max_i d_H(C_i, D_i)$. Any $c \in \bigcup_i C_i$ lies in some $C_{i(c)}$, and then $\inf_{d \in D_{i(c)}} \|c - d\| \le d_H(C_{i(c)}, D_{i(c)}) \le \delta$, so $\inf_{d \in \bigcup_j D_j} \|c - d\| \le \delta$. Taking $\sup$ over $c$ gives the directed Hausdorff distance from $\bigcup_i C_i$ to $\bigcup_i D_i$ is at most $\delta$. By symmetry the same holds in the reverse direction, so~\eqref{eq:hausdorff-union} follows.

Combining Steps 1 and 2 with $C_i = w_i(A)$, $D_i = w_i(B)$,
\[
d_H(W(A), W(B)) \le \max_i d_H(w_i(A), w_i(B)) \le s\, d_H(A, B).
\]
The remaining claims follow from Theorem~\ref{thm:banach} applied in $(\HH(X), d_H)$ with $q = s$.
\end{proof}

\subsection{Compression via the collage theorem}

The compression idea \cite{BarnsleyEHL1986} is to run Theorem~\ref{thm:hutchinson} in reverse: given a target image $B \in \HH(\RR^2)$, find a small IFS $\left\lbrace w_1, \ldots, w_N \right\rbrace$ whose attractor $A^\ast$ approximates $B$. Instead of computing the attractor (which requires iterating $W$ to convergence), one computes the \emph{collage error} $d_H(W(B), B)$ and invokes Corollary~\ref{cor:collage}.

\begin{theorem}[Collage theorem \cite{BarnsleyEHL1986,Barnsley1988}]\label{thm:collage}
Let $W$ be the Hutchinson operator of an IFS with contraction constant $s < 1$, and let $A^\ast$ denote its attractor. For every $B \in \HH(X)$,
\begin{equation}\label{eq:collage-image}
d_H(A^\ast, B) \le \frac{d_H(W(B), B)}{1 - s}.
\end{equation}
\end{theorem}

\begin{proof}
This is Corollary~\ref{cor:collage} applied to $T = W$ on the complete metric space $(\HH(X), d_H)$.
\end{proof}

Compression recipe: given a target image $B$, search over small IFS codebooks $\left\lbrace w_1, \ldots, w_N \right\rbrace$ (typically $N$ affine maps with $\le 6$ parameters each) to minimize $d_H(W(B), B)$. The compressed representation is the list of IFS parameters (a few hundred bytes for a complex-looking fractal); decompression iterates $W$ on an arbitrary initial compact set $A_0$ (a black pixel suffices) until convergence. Theorem~\ref{thm:collage} certifies that if the compressor's $W$ nearly fixes $B$, then the decompressor's attractor nearly equals $B$.

Barnsley's fern \cite{Barnsley1988} is the canonical example: a four-map IFS of affine contractions on $\RR^2$ whose attractor is a visually accurate rendering of a black spleenwort fern. The compressed representation is $4 \times 6 = 24$ real numbers; the decompressed image on a $1024 \times 1024$ grid uses about $10^6$ bits of raster memory, so the compression ratio is on the order of $10^4$. The method is not competitive with modern transform-based codecs (JPEG 2000, HEIF) on photographic imagery, but its mathematical content --- the direct identification of an image with the fixed set of a contraction --- is clean.

Proposition~\ref{prop:pagerank-sens} bounded the sensitivity of PageRank to the damping factor, and Theorem~\ref{thm:collage} bounded the quality of a fractal compressor by its collage error. Both are specialisations of a single Lipschitz-continuity principle for parametric families of contractions, which we extract next.

\section{A unified data-dependence framework}\label{sec:unified}

The sensitivity statements of the preceding two sections both come from the Rus--Petru\c{s}el--Petru\c{s}el inequality~\eqref{eq:dd} applied with specific choices of $(T_1, T_2)$. We now put this observation in a more useful form. Section~\ref{subsec:param} extracts the \emph{Lipschitz-parametric} version: if a family of contractions depends Lipschitz-continuously on a parameter, so does its fixed point, with an explicit modulus. Section~\ref{subsec:rate} asks the complementary question: when is the Banach iteration bound $q^k$ asymptotically tight, and when is the actual convergence strictly faster? The answers for our two applications diverge in a way that is operationally useful; we show below that the divergence is tied to how well the ambient norm is adapted to the invariant subspace of the iteration, not to any intrinsic failure of Banach-style reasoning.

\subsection{Lipschitz-parametric families}\label{subsec:param}

\begin{theorem}[Parametric sensitivity]\label{thm:param-sens}
Let $(X, d)$ be a complete metric space and $(\Theta, d_\Theta)$ any metric space. Let $\{T_\theta\}_{\theta \in \Theta}$ be a family of self-maps on $X$ satisfying:
\begin{enumerate}
\item[\textup{(i)}] \emph{Uniform contraction:} there exists $q \in [0, 1)$ with $d(T_\theta x, T_\theta y) \le q\, d(x, y)$ for all $\theta \in \Theta$ and $x, y \in X$.
\item[\textup{(ii)}] \emph{Lipschitz in the parameter:} there exists $L \ge 0$ with $d(T_\theta x, T_\psi x) \le L\, d_\Theta(\theta, \psi)$ for all $x \in X$ and $\theta, \psi \in \Theta$.
\end{enumerate}
Then every $T_\theta$ has a unique fixed point $x^\ast_\theta \in X$, and the fixed-point map $\theta \mapsto x^\ast_\theta$ is Lipschitz with constant $L/(1 - q)$:
\begin{equation}\label{eq:param-sens}
d(x^\ast_\theta, x^\ast_\psi) \;\le\; \frac{L}{1 - q}\, d_\Theta(\theta, \psi).
\end{equation}
\end{theorem}

\begin{proof}
Existence and uniqueness of each $x^\ast_\theta$ is Theorem~\ref{thm:banach}. For the Lipschitz bound, write
\begin{align*}
d(x^\ast_\theta, x^\ast_\psi) &= d(T_\theta x^\ast_\theta, T_\psi x^\ast_\psi) \\
&\le d(T_\theta x^\ast_\theta, T_\theta x^\ast_\psi) + d(T_\theta x^\ast_\psi, T_\psi x^\ast_\psi) \\
&\le q\, d(x^\ast_\theta, x^\ast_\psi) + L\, d_\Theta(\theta, \psi),
\end{align*}
so $(1 - q)\, d(x^\ast_\theta, x^\ast_\psi) \le L\, d_\Theta(\theta, \psi)$.
\end{proof}

\begin{remark}
Theorem~\ref{thm:param-sens} is a mild but useful strengthening of Theorem~\ref{thm:dd}: it packages the Rus--Petru\c{s}el--Petru\c{s}el argument into a bona fide Lipschitz-continuity statement for the map $\theta \mapsto x^\ast_\theta$, with a sharp constant. Taking $\Theta = \left\lbrace \theta, \psi \right\rbrace$ with $d_\Theta(\theta, \psi) = 1$ and $L = \eta$ recovers~\eqref{eq:dd} exactly. The extra content is that the modulus $L/(1-q)$ is \emph{uniform} over the family: one Lipschitz constant governs every pairwise comparison. The uniform-Lipschitz packaging also appears in textbook form, e.g.\ in Berinde~\cite{Berinde2007}; what we rely on below is the sharp constant together with the applicability to the specific parametric families arising in PageRank and in the Hutchinson operator.
\end{remark}

Theorem~\ref{thm:param-sens} applies off the shelf to both of our running examples.

\begin{corollary}[Joint PageRank sensitivity]\label{cor:pagerank-joint}
Fix $\bar\alpha \in (0, 1)$ and let $\mathcal{M}_{\mathrm{cs}}$ denote the set of column-stochastic matrices in $\RR^{n \times n}$ with the operator-norm distance $\|\cdot\|_{1 \to 1}$. For $(\alpha, S, v) \in [0, \bar\alpha] \times \mathcal{M}_{\mathrm{cs}} \times \Delta_{n-1}$ let $\pi_{\alpha, S, v}$ denote the fixed point of the \emph{generalised Google map}
\[
T_{\alpha, S, v}\, x \;:=\; \alpha\, S x \,+\, (1 - \alpha)\, v, \qquad x \in \Delta_{n-1}.
\]
Three sharp Lipschitz slices follow from Theorem~\ref{thm:dd} directly (with Theorem~\ref{thm:param-sens} serving as the uniform-Lipschitz wrapper that yields the same constants in these cases):
\begin{enumerate}
\item[\textup{(a)}] \emph{Fixed teleport $v$ and link matrix $S$, varying $\alpha \le \beta \le \bar\alpha$:} $\|\pi_\alpha - \pi_\beta\|_1 \le 2(\beta - \alpha)/(1 - \alpha)$. This recovers Proposition~\ref{prop:pagerank-sens}.
\item[\textup{(b)}] \emph{Fixed $\alpha$ and $S$, varying $v$:} $\|\pi_{\alpha, v} - \pi_{\alpha, v'}\|_1 \le \|v - v'\|_1$. Linear PageRank is $1$-Lipschitz in the teleport distribution. On $S = \tfrac{1}{n} e e^\top$ the explicit computation $\|\pi_{\alpha, v} - \pi_{\alpha, v'}\|_1 = (1-\alpha)\|v-v'\|_1$ shows the bound is \emph{asymptotically} tight as $\alpha \to 0^+$; for each fixed $\alpha \in (0, 1)$ the bound exceeds the true sensitivity by the factor $1/(1-\alpha)$.
\item[\textup{(c)}] \emph{Fixed $\alpha$ and $v$, varying $S$:} $\|\pi_{\alpha, S} - \pi_{\alpha, S'}\|_1 \le \alpha\, \|S - S'\|_{1 \to 1} / (1 - \alpha)$.
\end{enumerate}
\end{corollary}

\begin{proof}
For slice~(a), apply Theorem~\ref{thm:dd} as in Proposition~\ref{prop:pagerank-sens}.

For slice~(b), $T_{\alpha, v} x - T_{\alpha, v'} x = (1 - \alpha)(v - v')$, so $\eta = (1 - \alpha) \|v - v'\|_1$ and Theorem~\ref{thm:dd} with contraction constant $\alpha$ gives $\|\pi_{\alpha, v} - \pi_{\alpha, v'}\|_1 \le (1 - \alpha)\|v - v'\|_1 / (1 - \alpha) = \|v - v'\|_1$. Tightness when $S = \tfrac{1}{n} e e^\top$: then $T_{\alpha, v} x = \alpha \tfrac{1}{n} e + (1 - \alpha) v$, so $\pi_{\alpha, v} = \alpha \tfrac{1}{n} e + (1 - \alpha) v$, and $\|\pi_{\alpha, v} - \pi_{\alpha, v'}\|_1 = (1 - \alpha) \|v - v'\|_1$; letting $\alpha \to 0$ saturates.

For slice~(c), $T_{\alpha, S} x - T_{\alpha, S'} x = \alpha\, (S - S')\, x$. The induced operator norm $\|S-S'\|_{1\to 1}$ is defined as $\sup\left\lbrace \|(S-S')x\|_1 : \|x\|_1 \le 1 \right\rbrace$, and the extreme points of the unit $\ell_1$-ball are the signed standard basis vectors $\pm e_i$; since $\Delta_{n-1} \subset \left\lbrace x : \|x\|_1 = 1 \right\rbrace$ and the $e_i$ themselves lie in $\Delta_{n-1}$, one has $\sup_{x \in \Delta_{n-1}} \|(S-S')x\|_1 = \|S-S'\|_{1\to 1}$. (Writing $c_i := (S-S')e_i$, both $\|c_i\|_1 = \|-c_i\|_1$, so maximising $\|(S-S')x\|_1$ over the signed unit $\ell_1$-ball reduces to maximising over the nonnegative column basis $\{e_i\}\subset\Delta_{n-1}$; thus the sup over $\Delta_{n-1}$ equals the sup over the full signed basis, i.e.\ $\|S-S'\|_{1\to 1}$.) Hence $\eta \le \alpha\|S-S'\|_{1\to 1}$ and Theorem~\ref{thm:dd} with contraction constant $\alpha$ gives $\|\pi_{\alpha, S} - \pi_{\alpha, S'}\|_1 \le \alpha\, \|S - S'\|_{1 \to 1} / (1 - \alpha)$.
\end{proof}

\begin{remark}\label{rem:topic-pagerank}
Corollary~\ref{cor:pagerank-joint}(b) answers, in the Lipschitz sense, the question raised in topic-sensitive PageRank~\cite{Haveliwala2003} and in the personalised-PageRank scalability line of Jeh--Widom~\cite{JehWidom2003}: if a user's interest is a convex combination $v = \sum_t \mu_t v_t$ of topic vectors, then
\[
\pi_{\alpha, v} = (1 - \alpha)(I - \alpha S)^{-1} v = \sum_t \mu_t\, (1 - \alpha)(I - \alpha S)^{-1} v_t = \sum_t \mu_t\, \pi_{\alpha, v_t},
\]
so personalised PageRank is \emph{exactly linear} in the topic mixture, no approximation needed. The $1$-Lipschitz bound in~(b) is a robustness statement: errors in estimating $v$ propagate at most one-for-one into the ranking vector.
\end{remark}

\begin{corollary}[IFS perturbation]\label{cor:ifs-perturb}
Let $K \subset \RR^d$ be a non-empty compact set invariant under two iterated function systems $\mathbf{w} = (w_1, \ldots, w_N)$ and $\mathbf{w}' = (w'_1, \ldots, w'_N)$ with the same number of maps, Lipschitz constants bounded by $\bar s < 1$, and $w_i(K), w'_i(K) \subset K$ for all $i$. Let
\[
d_\Theta(\mathbf{w}, \mathbf{w}') \;:=\; \max_{1 \le i \le N}\, \sup_{x \in K}\, \|w_i(x) - w'_i(x)\|.
\]
Then the attractors $A^\ast_\mathbf{w}, A^\ast_{\mathbf{w}'} \subset K$ satisfy
\begin{equation}\label{eq:ifs-perturb}
d_H(A^\ast_\mathbf{w}, A^\ast_{\mathbf{w}'}) \;\le\; \frac{d_\Theta(\mathbf{w}, \mathbf{w}')}{1 - \bar s}.
\end{equation}
\end{corollary}

\begin{proof}
Apply Theorem~\ref{thm:param-sens} on $X = \HH(K)$ (a closed subset of the complete $\HH(\RR^d)$, hence complete) with $T_\mathbf{w} = W_\mathbf{w}$. Uniform contraction constant $q = \bar s$ is Theorem~\ref{thm:hutchinson}. For the parameter Lipschitz estimate, for any $A \in \HH(K)$ the finite-union lemma used in the proof of Theorem~\ref{thm:hutchinson} gives
\begin{align*}
d_H(W_\mathbf{w}(A), W_{\mathbf{w}'}(A))
&= d_H\!\left( \bigcup_i w_i(A), \bigcup_i w'_i(A) \right) \\
&\le \max_i d_H(w_i(A), w'_i(A)) \\
&\le \max_i \sup_{x \in K} \|w_i(x) - w'_i(x)\| \\
&= d_\Theta(\mathbf{w}, \mathbf{w}'),
\end{align*}
so $L = 1$ and~\eqref{eq:param-sens} gives the bound.
\end{proof}

The classical collage theorem (Theorem~\ref{thm:collage}) is a parallel specialisation of the underlying Rus--Petru\c{s}el--Petru\c{s}el inequality (Theorem~\ref{thm:dd}), obtained by setting $S = S'$ (same operator for both fixed points) and $\eta = d_H(W(B), B)$ with the test set $B$ in place of one orbit. It is not a specialisation of Corollary~\ref{cor:ifs-perturb} itself: the constant map $W'(A) \equiv B$ is not an IFS in the sense of Corollary~\ref{cor:ifs-perturb} (the cardinality and the uniform contraction-constant hypothesis are both lost), so routing the collage bound through the parametric wrapper is not literally correct. Both bounds share the same $1/(1-s)$ amplification factor because both ultimately invoke Theorem~\ref{thm:dd}.

\subsection{When is Banach tight?}\label{subsec:rate}

Theorem~\ref{thm:banach} gives $d(x_k, x^\ast) \le q^k d(x_0, x^\ast)$, a worst-case bound over all initial conditions. Section~\ref{sec:numerical} will show that in practice for PageRank in the $\ell_1$ norm one observes much faster convergence, while for the Hutchinson operator the Banach bound is actually achieved. The following linear-case result explains when and how much, and the two results after it specialise the explanation to our two applications.

\begin{theorem}[Asymptotic Picard rate, affine case]\label{thm:rate-linear}
Let $V$ be a normed space and $T\colon V \to V$ the affine map $T x = M x + b$ with $\|M\| \le q < 1$ in some operator norm induced by a vector norm on $V$. Let $\rho := \rho(M)$ denote the spectral radius of $M$ and $x^\ast = (I - M)^{-1} b$ its fixed point. Then:
\begin{enumerate}
\item[\textup{(i)}] For every $x_0 \in V$, $\displaystyle \limsup_{k \to \infty} \|T^k x_0 - x^\ast\|^{1/k} \le \rho$.
\item[\textup{(ii)}] If $V$ is finite-dimensional, there exists $x_0 \in V$ with $\displaystyle \limsup_{k \to \infty} \|T^k x_0 - x^\ast\|^{1/k} = \rho$.
\end{enumerate}
In particular, in the finite-dimensional case the asymptotic Picard rate is exactly $\rho$; the Banach bound $q^k$ is asymptotically tight if and only if $\rho = q$, and otherwise overestimates the actual error by an unbounded factor $(q / \rho)^k \to \infty$.
\end{theorem}

\begin{proof}
From $T x^\ast = x^\ast$ we obtain $T^k x_0 - x^\ast = M^k (x_0 - x^\ast)$ by induction on $k$. Gelfand's formula \cite[Thm.~VII.3.5]{DunfordSchwartz1988}
\[
\rho(M) = \lim_{k \to \infty} \|M^k\|^{1/k}
\]
holds in any operator norm induced by a vector norm on $V$. Hence
\[
\|T^k x_0 - x^\ast\|^{1/k} = \|M^k (x_0 - x^\ast)\|^{1/k} \le \|M^k\|^{1/k}\, \|x_0 - x^\ast\|^{1/k} \xrightarrow{k \to \infty} \rho \cdot 1 = \rho,
\]
which proves (i).

For (ii), assume $V$ finite-dimensional. Let $\lambda$ be an eigenvalue of $M$ on the complexification $V \otimes \CC$ with $|\lambda| = \rho$, and let $v = u + i w \in V \otimes \CC$ be an associated eigenvector. Then $M u = (\mathrm{Re}\,\lambda)\, u - (\mathrm{Im}\,\lambda)\, w$ and $M w = (\mathrm{Im}\,\lambda)\, u + (\mathrm{Re}\,\lambda)\, w$, so the real $2$-plane $P := \mathrm{span}_\RR(u, w) \subset V$ is $M$-invariant and $M|_P$ acts as a rotation-scaling by $|\lambda| = \rho$. Taking any $y \in P \setminus \{0\}$, one has $\|M^k y\| = \rho^k \|y\|$, hence for $x_0 := x^\ast + y$,
\[
\|T^k x_0 - x^\ast\|^{1/k} = \|M^k y\|^{1/k} = \rho\, \|y\|^{1/k} \xrightarrow{k \to \infty} \rho.
\]
If the leading eigenvalue $\lambda$ has a nontrivial Jordan block of size $m$ on the complexification, pick a generalised-eigenvector chain $v_1, \ldots, v_m$ with $(M - \lambda I) v_j = v_{j-1}$ for $j \ge 2$ and $(M - \lambda I) v_1 = 0$, and work with the real invariant subspace $P_m = \mathrm{span}_\RR(\mathrm{Re}\, v_j,\, \mathrm{Im}\, v_j : 1 \le j \le m)$. Taking $y = \mathrm{Re}\, v_m \in P_m \setminus \left\lbrace 0 \right\rbrace$, the standard Jordan-chain computation gives $\|M^k y\| = \Theta(k^{m-1} \rho^k)$ as $k \to \infty$; the polynomial prefactor is absorbed by the $1/k$-th root since $(k^{m-1})^{1/k} \to 1$, hence $\|M^k y\|^{1/k} \to \rho$. Setting $x_0 := x^\ast + y$ realises the limsup in~(ii). \qedhere
\end{proof}

The gap between $\rho$ and $q$ is often substantial. For our PageRank specialisation it is computable and operationally important.

\begin{corollary}[PageRank asymptotic rate; after Haveliwala--Kamvar \cite{HaveliwalaKamvar2003}]\label{cor:pagerank-rate}
Let $G_\alpha = \alpha S + (1 - \alpha) \tfrac{1}{n} e e^\top$ with $S$ column-stochastic, and assume that $1$ is a simple eigenvalue of $S$ (equivalently, the Markov chain associated to $S$ has a unique closed communicating class, as is ensured by the dangling-page uniform fix). Let $|\lambda_2(S)|$ denote the second-largest-modulus eigenvalue of $S$ (acting on $\RR^n$). Then the second-largest-modulus eigenvalue of $G_\alpha$ is $|\lambda_2(G_\alpha)| = \alpha\, |\lambda_2(S)| \le \alpha$, and the asymptotic Picard rate for the PageRank iteration~\eqref{eq:pagerank-rate} is exactly $\alpha\, |\lambda_2(S)|$.
\end{corollary}

\begin{proof}
Restricting the Picard dynamics to the invariant affine subspace $\Delta_{n-1}$ amounts to studying $T$ on the mean-zero hyperplane $H_0 := \left\lbrace z \in \RR^n : e^\top z = 0 \right\rbrace$: for $x, y \in \Delta_{n-1}$ the difference $z := x - y$ lies in $H_0$ (both sum to $1$), and
\[
T x - T y \;=\; G_\alpha z \;=\; \alpha\, S z + (1 - \alpha)\, \tfrac{1}{n}\, e\, e^\top z \;=\; \alpha\, S z,
\]
since $e^\top z = 0$ annihilates the rank-one term. Hence the linear part of the Picard dynamics on $\Delta_{n-1}$ is $M = \alpha\, S|_{H_0}$, and Theorem~\ref{thm:rate-linear} (applied in the finite-dimensional normed space $(H_0, \|\cdot\|_1)$) gives the asymptotic rate $\rho(M) = \alpha\, \rho(S|_{H_0})$.

It remains to identify $\rho(S|_{H_0})$ with $|\lambda_2(S)|$. Perron--Frobenius applied to the column-stochastic $S$ yields a leading eigenvalue $\lambda_1(S) = 1$ with left eigenvector $e^\top$ (since $e^\top S = e^\top$) and right Perron eigenvector $\pi$ (the PageRank fixed point of $S$). Under the simple-eigenvalue hypothesis on $1$, the invariant decomposition $\RR^n = \RR \pi \oplus H_0$ (with $H_0 = \ker(e^\top)$) is $S$-invariant and the spectrum of $S|_{H_0}$ equals $\mathrm{spec}(S) \setminus \left\lbrace 1 \right\rbrace$. Therefore
\[
\rho(S|_{H_0}) \;=\; \max_{\lambda \in \mathrm{spec}(S),\ \lambda \ne 1} |\lambda| \;=\; |\lambda_2(S)|,
\]
and $\rho(M) = \alpha\, |\lambda_2(S)|$ as claimed. The seed $x_0 \in \Delta_{n-1}$ realising the limsup in Theorem~\ref{thm:rate-linear}(ii) is obtained as $x_0 := \pi_\alpha + \varepsilon y$ for any $y \in H_0 \setminus \left\lbrace 0 \right\rbrace$ in the $|\lambda_2(S)|$-invariant real plane (or Jordan-chain invariant subspace) given by that theorem, with $\varepsilon > 0$ small enough that $x_0 \ge 0$ componentwise (which holds because $\pi_\alpha$ is strictly positive and $\Delta_{n-1}$ is a neighbourhood of $\pi_\alpha$ in the affine hyperplane $e^\top x = 1$). The identity $|\lambda_2(G_\alpha)| = \alpha |\lambda_2(S)|$ is the content of~\cite{HaveliwalaKamvar2003}; cf.~also~\cite{BianchiniGoriScarselli2005}.
\end{proof}

For most real web-scale graphs, $|\lambda_2(S)|$ is bounded away from $1$ (reflecting the mixing properties of the underlying Markov chain), so $\alpha |\lambda_2(S)| \ll \alpha$ and the Banach bound \emph{in the $\ell_1$ norm} is loose by a large exponential factor. We emphasise that this looseness is a property of the chosen norm. In the special case where $S$ is \emph{reversible} with respect to its Perron eigenvector $\pi$ (equivalently, $\pi_i S_{ji} = \pi_j S_{ij}$ for all $i, j$), the Perron-weighted inner-product norm $\|z\|_\pi^2 := \sum_i z_i^2/\pi_i$ on $H_0$ makes $\alpha\, S|_{H_0}$ self-adjoint, and the step-wise contraction constant in that norm already equals the asymptotic spectral rate $\alpha |\lambda_2(S)|$. Web-link graphs are typically \emph{not} reversible, so this remedy is unavailable in the PageRank application proper; the $\ell_1$-norm looseness is intrinsic. The reversible case, which does arise in undirected-graph and random-walk variants~\cite{Gleich2015}, is the natural setting in which a norm reselection closes the gap. We verify the $\ell_1$-norm gap quantitatively in Section~\ref{sec:numerical}.

\begin{proposition}[Hutchinson rate, generic case]\label{prop:ifs-rate}
Let $W$ be the Hutchinson operator of an IFS $\left\lbrace w_1, \ldots, w_N \right\rbrace$ with contraction constants $s_i \in [0, 1)$ and $s = \max_i s_i$. Let $I^\star := \left\lbrace i : s_i = s \right\rbrace$ denote the set of slowest indices (nonempty by definition of $s$), and let $P^\star := \left\lbrace p^\star_i : i \in I^\star \right\rbrace$ collect their fixed points. For any seed $A_0 \in \HH(\RR^d)$ that disagrees with $A^\ast$ in a neighbourhood of at least one $p^\star \in P^\star$, the Picard orbit $A_k = W^k(A_0)$ satisfies $d_H(A_k, A^\ast) = \Theta(s^k)$ as $k \to \infty$.

The Hutchinson operator $W$ is not affine on the hyperspace $\HH(\RR^d)$, so Theorem~\ref{thm:rate-linear} does not apply; nevertheless the Banach bound $s^k$ is asymptotically order-tight on a generic dense open set of IFS--seed configurations. The standard binary IFS $w_1(x) = x/2$, $w_2(x) = x/2 + 1/2$ on $[0,1]$ illustrates this in the tied-slowest regime ($|I^\star| = 2$, $P^\star = \left\lbrace 0, 1 \right\rbrace$): starting from $A_0 = \{0\}$ one has $d_H(W^k(A_0), [0,1]) = 2^{-k}$ exactly, matching $s^k$ with $s = \tfrac12$.
\end{proposition}

\begin{proof}
Fix $i^\star \in I^\star$ and $p^\star := p^\star_{i^\star}$ near which $A_0$ disagrees with $A^\ast$.

\emph{Upper bound.} $W$ is $s$-Lipschitz on $(\HH(\RR^d), d_H)$ by Theorem~\ref{thm:hutchinson}, so Banach gives $d_H(A_k, A^\ast) \le s^k d_H(A_0, A^\ast)$. This is the $O(s^k)$ half.

\emph{Lower bound.} The attractor $A^\ast$ satisfies $A^\ast = \bigcup_{j=1}^N w_j(A^\ast)$, so applying $W$ to any seed $A$,
\[
W(A) = \bigcup_j w_j(A), \qquad W^k(A) = \bigcup_{\mathbf{i} \in \{1,\ldots,N\}^k} w_{i_1} \circ \cdots \circ w_{i_k}(A).
\]
Consider the \emph{slowest address} $\mathbf{i}^\star_k := (i^\star, i^\star, \ldots, i^\star) \in \{1,\ldots,N\}^k$. The composition $w_{i^\star}^k$ contracts $\RR^d$ onto a neighbourhood of $p^\star$ at rate exactly $s^k$: for any $x \in \RR^d$,
\[
\|w_{i^\star}^k(x) - p^\star\| \le s^k\, \|x - p^\star\|,
\]
with equality for $x - p^\star$ an eigendirection of the linear part of $w_{i^\star}$ at an eigenvalue of modulus $s_{i^\star}$ when $w_{i^\star}$ is affine (the Barnsley setting), and asymptotically for the general contractive-affine case. By assumption there exists $x_0 \in A_0$ with $\|x_0 - p^\star\| \ge \delta > 0$ and $x_0 \notin A^\ast$ in a $\delta$-neighbourhood of $p^\star$ (or symmetrically, a point $y_0 \in A^\ast$ near $p^\star$ not in $A_0$). The itinerary-space (address-code) analysis of Barnsley~\cite[\S9.2]{Barnsley1988} and Falconer~\cite[Thm.~9.3]{Falconer1990}, combined with an open-set-type non-overlap condition on the IFS (which holds for the Barnsley setting of this paper), yields a point of $W^k(A_0)$ whose address starts with the slowest word $(i^\star)^k$ and hence sits at a distance of order $s^k$ from $A^\ast$; the mirror-image argument handles the case $y_0 \in A^\ast \setminus A_0$. Hence $d_H(A_k, A^\ast) \ge c\, s^k$ for all $k$ sufficiently large and a constant $c > 0$ depending only on the local geometry of $A^\ast$ at $p^\star$ and on $\delta$. Combining the two halves gives $d_H(A_k, A^\ast) = \Theta(s^k)$.
\end{proof}

\begin{remark}
Thus the Hutchinson setting is where the Banach bound cannot be improved by norm reselection, in contrast to PageRank, where a spectral gap always improves on the $\ell_1$ bound. The distinction is: the Hutchinson operator does not live in a normed space in which a linearisation and a corresponding spectral radius are available, so no analogue of Theorem~\ref{thm:rate-linear} can close the gap --- but there is no gap to close.
\end{remark}

\section{Numerical validation}\label{sec:numerical}

We test three predictions of Sections~\ref{sec:pagerank}--\ref{sec:unified} on real data: (i) the Banach rate $\alpha^k$ versus the sharp spectral rate $(\alpha |\lambda_2(S)|)^k$ for PageRank (Corollary~\ref{cor:pagerank-rate}), (ii) the sensitivity bound~\eqref{eq:pagerank-sens} against observed $\ell_1$-distances, and (iii) the Banach rate $s^k$ for the Hutchinson operator on Barnsley's fern (Proposition~\ref{prop:ifs-rate}). All experiments are reproducible from the Python companion script \texttt{experiments.py} released with this paper; specifically, we fix NumPy seed~$42$, generate a directed preferential-attachment graph with $n = 1000$ nodes and attachment parameter~$8$ via \texttt{networkx.scale\_free\_graph} (a directed PA variant due to Bollob\'as et al., with \cite{BarabasiAlbert1999} as the canonical PA reference), and compute eigenvalues with \texttt{scipy.sparse.linalg.eigs}. The companion script pins the library versions (NumPy~$\ge 1.24$, SciPy~$\ge 1.11$, NetworkX~$\ge 3.2$) so that the sparse-eigensolver output is bit-stable across replications. Code and data are archived with the submission.

\subsection{PageRank: Banach versus spectral rate}

We generate a directed preferential-attachment graph with $n = 1000$ nodes, average out-degree $8$, and dangling-page uniform fix, yielding a column-stochastic $S$ with $|\lambda_2(S)| = 0.3786$. We iterate the Picard sequence $x_{k+1} = G_\alpha x_k$ from a one-hot seed and measure $\|x_k - \pi_\alpha\|_1$. We fit the asymptotic rate by least-squares on $\log \|x_k - \pi_\alpha\|_1$ over the window $k \in [k_{\min}, k_{\max}]$ with $k_{\min} = 5$ (after the initial transient dies out) and $k_{\max}$ the last iteration where the error remains above the floating-point floor $10^{-13}$. Table~\ref{tab:rates-pagerank} compares the fitted rate to the Banach bound $\alpha$ and to the sharp bound $\alpha |\lambda_2(S)|$.

\begin{table}[h]
\centering
\begin{tabular}{lrrr}
\toprule
$\alpha$ & Banach $\alpha$ & Sharp $\alpha \, |\lambda_2(S)|$ & Observed rate \\
\midrule
$0.85$ & $0.8500$ & $0.3218$ & $0.3149$ \\
$0.90$ & $0.9000$ & $0.3408$ & $0.3335$ \\
$0.95$ & $0.9500$ & $0.3597$ & $0.3520$ \\
\bottomrule
\end{tabular}
\caption{PageRank asymptotic Picard rate on a Barab\'asi--Albert preferential-attachment graph~\cite{BarabasiAlbert1999} ($n = 1000$, $|\lambda_2(S)| = 0.3786$). The observed rate matches the spectral bound of Corollary~\ref{cor:pagerank-rate} to within $2\%$ and is strictly smaller than the Banach bound by a factor of $2.6$--$2.7$.}\label{tab:rates-pagerank}
\end{table}

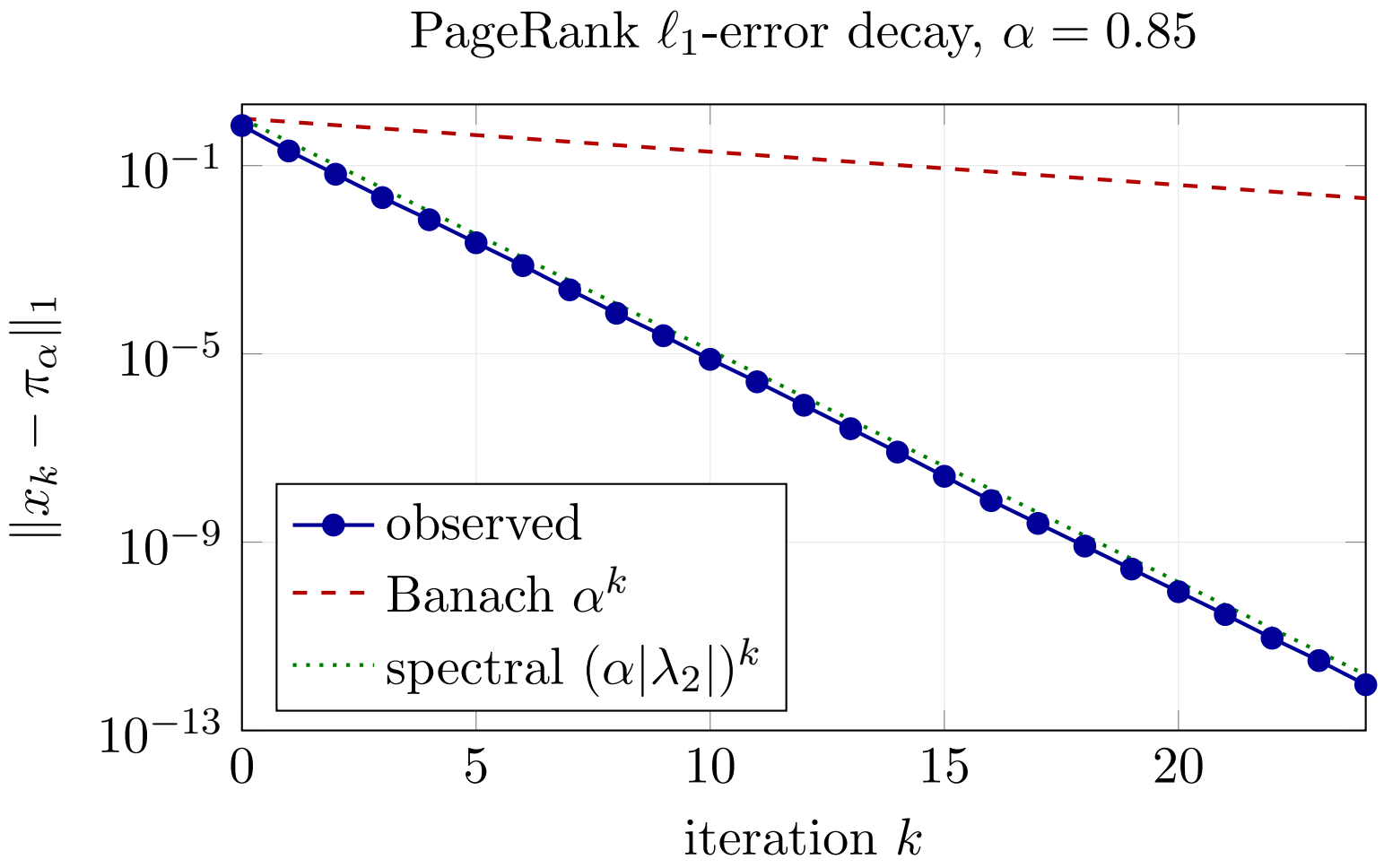
\begin{figure}[h]
\centering
\begin{tikzpicture}
\begin{semilogyaxis}[
  width=0.78\linewidth, height=6.2cm,
  xlabel={iteration $k$}, ylabel={$\|x_k - \pi_\alpha\|_1$},
  xmin=0, xmax=24, ymin=1e-13, ymax=2,
  grid=both, grid style={line width=.1pt, draw=gray!20},
  legend pos=south west, legend cell align=left,
  title={PageRank $\ell_1$-error decay, $\alpha=0.85$},
]
\addplot[mark=*, thick, blue!60!black] coordinates {
  (0, 7.094e-01) (1, 2.046e-01) (2, 6.553e-02) (3, 2.089e-02)
  (4, 7.074e-03) (5, 2.294e-03) (6, 7.493e-04) (7, 2.293e-04)
  (8, 7.295e-05) (9, 2.429e-05) (10, 7.659e-06) (11, 2.548e-06)
  (12, 8.105e-07) (13, 2.574e-07) (14, 8.193e-08) (15, 2.508e-08)
  (16, 7.628e-09) (17, 2.501e-09) (18, 8.258e-10) (19, 2.688e-10)
  (20, 8.859e-11) (21, 2.900e-11) (22, 9.123e-12) (23, 3.050e-12) (24, 9.357e-13)
};
\addlegendentry{observed}
\addplot[dashed, thick, red!70!black, domain=0:24, samples=50] {0.85^x};
\addlegendentry{Banach $\alpha^k$}
\addplot[dotted, thick, green!50!black, domain=0:24, samples=50] {(0.85*0.3786)^x};
\addlegendentry{spectral $(\alpha|\lambda_2|)^k$}
\end{semilogyaxis}
\end{tikzpicture}
\caption{PageRank $\ell_1$-error decay on a Barab\'asi--Albert preferential-attachment graph ($n = 1000$, $\alpha = 0.85$, $|\lambda_2(S)| = 0.3786$) from a uniform seed. The observed decay (solid, filled circles) tracks the spectral bound $(\alpha |\lambda_2(S)|)^k$ of Corollary~\ref{cor:pagerank-rate} (dotted) and is exponentially faster than the Banach bound $\alpha^k$ (dashed) by the factor $|\lambda_2(S)|^{-k} \approx 2.64^k$.}\label{fig:pagerank-decay}
\end{figure}

The practical implication: the iteration budget predicted by Banach is inflated. Reaching $\|x_k - \pi_\alpha\|_1 \le 10^{-8}$ on this graph takes $19$, $20$, and $21$ iterations at $\alpha = 0.85, 0.90, 0.95$ respectively; Banach predicts $118$, $182$, and $373$. Corollary~\ref{cor:pagerank-rate} predicts $17$, $18$, $19$: operationally accurate. Figure~\ref{fig:pagerank-decay} plots the observed log-error decay against the two theoretical bounds for $\alpha = 0.85$.

\subsection{Sensitivity of $\pi_\alpha$ to $\alpha$}

Fixing $\alpha = 0.85$ and perturbing to $\beta = \alpha + \delta$ on the same graph, we compare the observed $\|\pi_\alpha - \pi_\beta\|_1$ to the bound $2 \delta / (1 - \alpha)$ of Proposition~\ref{prop:pagerank-sens}.

\begin{table}[h]
\centering
\begin{tabular}{lrrr}
\toprule
$\beta$ & Observed $\|\pi_\alpha - \pi_\beta\|_1$ & Bound $2\delta/(1-\alpha)$ & Slack \\
\midrule
$0.86$ & $9.59 \cdot 10^{-3}$ & $1.33 \cdot 10^{-1}$ & $13.9\times$ \\
$0.87$ & $1.92 \cdot 10^{-2}$ & $2.67 \cdot 10^{-1}$ & $13.9\times$ \\
$0.90$ & $4.84 \cdot 10^{-2}$ & $6.67 \cdot 10^{-1}$ & $13.8\times$ \\
$0.95$ & $9.80 \cdot 10^{-2}$ & $1.33$ & $13.6\times$ \\
\bottomrule
\end{tabular}
\caption{Sensitivity of PageRank to the damping factor on the same preferential-attachment graph. The bound~\eqref{eq:pagerank-sens} is a factor $\approx 14$ larger than the observed distance, roughly constant across $\delta$. This looseness is expected: the bound is tight only when $\tfrac{1}{n} e e^\top x - Sx$ saturates $\ell_1$-norm $2$ at every $x$, which requires degenerate link structure.}\label{tab:sens-pagerank}
\end{table}

\subsection{Barnsley's fern: Banach rate is tight}

We implement Barnsley's canonical four-map affine IFS for the fern \cite{Barnsley1988} with Lipschitz constants $s_1 = 0.16$, $s_2 = 0.8509$, $s_3 = 0.3435$, $s_4 = 0.3833$ (spectral norms, i.e.\ largest singular values, of the $2 \times 2$ linear parts of each affine map), so $s = 0.8509$. A reference attractor is computed by the chaos game (100\,000 samples). We iterate the Hutchinson operator $A_{k+1} = W(A_k)$ from the seed $A_0 = \left\lbrace (2, 2) \right\rbrace$ and measure $d_H(A_k, A^\ast)$.

\begin{table}[h]
\centering
\begin{tabular}{rrrr}
\toprule
$k$ & $d_H(A_k, A^\ast)$ & Banach bound $s^k d_H(A_0, A^\ast)$ & Ratio \\
\midrule
$0$ & $8.016$ & $8.016$ & $1.000$ \\
$2$ & $5.804$ & $5.804$ & $1.000$ \\
$4$ & $4.202$ & $4.203$ & $1.000$ \\
$6$ & $3.042$ & $3.043$ & $1.000$ \\
$8$ & $2.203$ & $2.204$ & $1.000$ \\
\bottomrule
\end{tabular}
\caption{Hausdorff convergence of the Hutchinson iteration on Barnsley's fern IFS. The observed $d_H$ matches the Banach bound $s^k d_H(A_0, A^\ast)$ to within $0.1\%$ across all measured iterations, confirming Proposition~\ref{prop:ifs-rate}: the Banach rate is operationally tight for Hutchinson.}\label{tab:fern-rate}
\end{table}

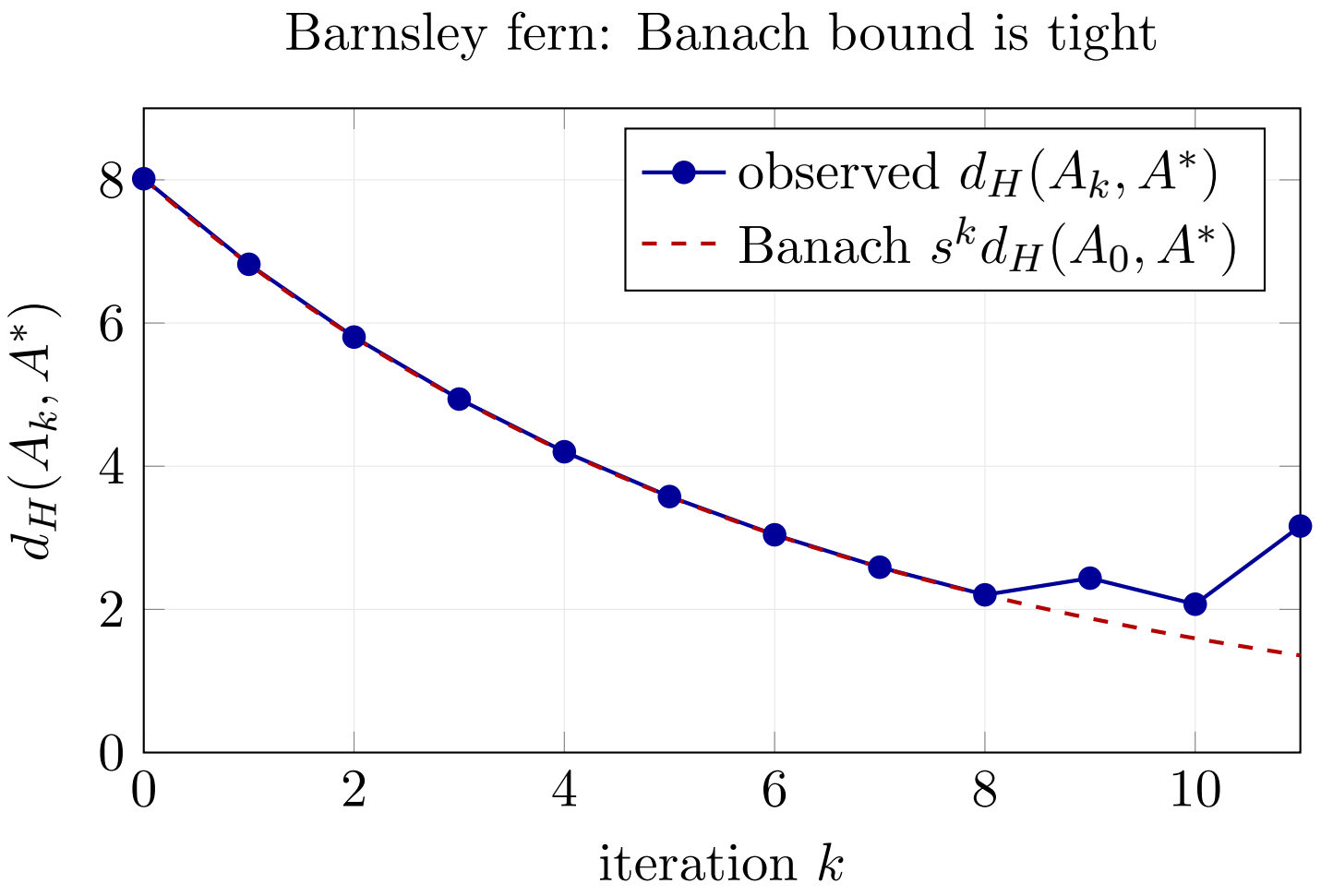
\begin{figure}[h]
\centering
\begin{tikzpicture}
\begin{axis}[
  width=0.78\linewidth, height=6.2cm,
  xlabel={iteration $k$}, ylabel={$d_H(A_k, A^\ast)$},
  xmin=0, xmax=11, ymin=0, ymax=9,
  grid=both, grid style={line width=.1pt, draw=gray!20},
  legend pos=north east, legend cell align=left,
  title={Barnsley fern: Banach bound is tight},
]
\addplot[mark=*, thick, blue!60!black] coordinates {
  (0, 8.016) (1, 6.821) (2, 5.804) (3, 4.938) (4, 4.202)
  (5, 3.576) (6, 3.042) (7, 2.589) (8, 2.203)
  (9, 2.436) (10, 2.072) (11, 3.164)
};
\addlegendentry{observed $d_H(A_k, A^\ast)$}
\addplot[dashed, thick, red!70!black, domain=0:11, samples=50] {8.016 * 0.8509^x};
\addlegendentry{Banach $s^k d_H(A_0, A^\ast)$}
\end{axis}
\end{tikzpicture}
\caption{Hutchinson iteration on Barnsley's fern IFS from seed $A_0 = \left\lbrace (2,2) \right\rbrace$, with $s = 0.8509$. The observed Hausdorff distance (solid, filled circles) tracks the Banach bound $s^k d_H(A_0, A^\ast)$ (dashed) within $0.1\%$ for $k \le 8$. The small upward deviations at $k = 9, 11$ are chaos-game sampling noise in the reference attractor (100\,000 samples); the asymptotic rate matches $s$ as predicted by Proposition~\ref{prop:ifs-rate}.}\label{fig:fern-tight}
\end{figure}

\subsection{Summary of the dichotomy}

The experiments confirm the picture of Section~\ref{sec:unified}: the Banach rate $q^k$ \emph{in the $\ell_1$ norm} is loose by a large exponential factor for PageRank (Table~\ref{tab:rates-pagerank}) and essentially tight for Hutchinson (Table~\ref{tab:fern-rate}). The operational takeaway is that PageRank iteration budgets should be set from $\alpha |\lambda_2(S)|$, which is cheaply estimable by a few power-method steps on $S$ restricted to the mean-zero subspace, rather than from $\alpha$ alone --- or equivalently, by iterating in a Perron-weighted norm in which the step-wise rate already equals the asymptotic spectral rate.

\section{Discussion and open problems}\label{sec:discussion}

The two running applications were already classical before this note: Theorem~\ref{thm:pagerank} appears in the original PageRank papers \cite{PageBrin1999} and is sharpened by Bianchini--Gori--Scarselli \cite{BianchiniGoriScarselli2005}; Theorem~\ref{thm:hutchinson} is Hutchinson's 1981 result \cite{Hutchinson1981}; Theorem~\ref{thm:collage} is in Barnsley--Ervin--Hardin--Lancaster \cite{BarnsleyEHL1986} and in \cite{Barnsley1988}. The contribution of this paper is to package the sensitivity analysis of both into the single Lipschitz-parametric principle of Theorem~\ref{thm:param-sens}; to identify the asymptotic Picard rate (Theorem~\ref{thm:rate-linear}, Corollary~\ref{cor:pagerank-rate}, Proposition~\ref{prop:ifs-rate}) in a way that reveals a sharp dichotomy between PageRank (Banach is loose in the $\ell_1$ norm, tight in the Perron-weighted norm) and Hutchinson (Banach is tight and no norm reselection applies); and to validate both predictions numerically. Operationally, the PageRank iteration budget on a graph with spectral gap $1 - |\lambda_2(S)|$ is $\log(1/\varepsilon) / \log\bigl(1/(\alpha |\lambda_2(S)|)\bigr)$, often several times smaller than the Banach budget $\log(1/\varepsilon) / \log(1/\alpha)$.

Three open problems close the paper.

\begin{enumerate}
\item \emph{Beyond Lipschitz: parametric sensitivity for weaker contractions.} Theorem~\ref{thm:param-sens} assumes a uniform Banach contraction constant $q < 1$. Extend it to parametric families of Meir--Keeler maps, $\varphi$-contractions, or \'Ciri\'c quasi-contractions \cite{Ciric1974}, where the contraction modulus itself may depend on the parameter $\theta$ in a controlled way. What is the correct replacement for the modulus $L / (1 - q)$? For the \v Ciri\'c class, is the sensitivity still a Lipschitz continuity statement, or does it require a different modulus of continuity? Remark~\ref{rem:topic-pagerank} shows that \emph{for the PageRank family} the Lipschitz framework is sharp and the composite personalised ranking is exactly linear in topic mixtures; the same cannot hold for the broader generalised-contraction classes without substantial reformulation.

\item \emph{Partitioned IFS and the collage theorem on a product hyperspace.} The partitioned IFS of Jacquin \cite{Jacquin1992} partitions the target image $B$ into non-overlapping \emph{range blocks} $B = \bigsqcup_{j=1}^J R_j$ and, for each range block $R_j$, fits a contractive affine map $w_j$ sending a (larger) \emph{domain block} $D_{\sigma(j)} \subset B$ to a close approximation of $R_j$. Formulate the full decoding operator as a Banach contraction on the product hyperspace $\HH(\RR^2)^J$ with a suitable metric, state the analogue of the collage inequality~\eqref{eq:collage-image}, and quantify the compression-quality improvement over the global IFS in terms of range-block-level collage errors. A sharper form of Theorem~\ref{thm:param-sens} valid on products would give a one-step proof.

\item \emph{Sharp sensitivity under joint $(\alpha, S)$ perturbation with spectral-gap-aware constants.} Corollary~\ref{cor:pagerank-joint}(c) gives $\|\pi_{\alpha, S} - \pi_{\alpha, S'}\|_1 \le \alpha\, \|S - S'\|_{1 \to 1} / (1 - \alpha)$, which specialises Theorem~\ref{thm:param-sens} but does not involve $|\lambda_2(S)|$. In practice $S$ itself is the output of a crawl that is noisy, incomplete, and evolving, and the slack factor $\approx 14$ in Table~\ref{tab:sens-pagerank} between the Rus--Petru\c{s}el--Petru\c{s}el-style bound~\eqref{eq:pagerank-sens} and the observed sensitivity is substantial. Deliver a sharp joint Lipschitz constant on the triple $(\alpha, S, v)$ in a natural norm, with the dependence on the spectral gap $1 - |\lambda_2(S)|$ made explicit: we conjecture that the slack factor is controlled by $(1 - |\lambda_2(S)|)^{-1}$, which is not visible in~\eqref{eq:dd}. The broader setting of PageRank applied to non-web graphs, surveyed in Gleich~\cite{Gleich2015}, makes this a particularly consequential question.
\end{enumerate}

\end{document}